\documentclass[11pt]{amsart}

\usepackage[T1]{fontenc}
\usepackage{lmodern}
\usepackage{amssymb}
\usepackage{silence}
\usepackage[expansion=false]{microtype}
\usepackage[hidelinks]{hyperref}
\usepackage{needspace}

\newtheorem{theorem}{Theorem}[section]
\newtheorem{proposition}[theorem]{Proposition}
\newtheorem{lemma}[theorem]{Lemma}
\newtheorem{corollary}[theorem]{Corollary}
\newtheorem*{fieldcriterion}{Theorem~\ref{thm:fields}}
\newtheorem*{brauercriterion}{Corollary~\ref{cor:brauer}}
\theoremstyle{definition}
\newtheorem{definition}[theorem]{Definition}
\newtheorem{example}[theorem]{Example}
\theoremstyle{remark}
\newtheorem{remark}[theorem]{Remark}
\numberwithin{equation}{section}

\newcommand{\Q}{\mathbb Q}
\newcommand{\C}{\mathbb C}
\newcommand{\R}{\mathbb R}
\newcommand{\Fp}{\mathbb F_p}
\newcommand{\Ftwo}{\mathbb F_2}
\DeclareMathOperator{\Gal}{Gal}
\DeclareMathOperator{\Ind}{Ind}
\DeclareMathOperator{\Br}{Br}
\DeclareMathOperator{\Arf}{Arf}
\DeclareMathOperator{\Hom}{Hom}
\DeclareMathOperator{\GL}{GL}

\title[Characters with isomorphic inductions]{Characters of prime order with isomorphic inductions}
\author{Yuta Katayama}
\address{Department of Mathematics, Faculty of Science Division I, Tokyo University of Science, 1-3 Kagurazaka, Shinjuku-ku, Tokyo 162-8601, Japan}
\email{ykatayama@rs.tus.ac.jp}
\author{Sho Yoshikawa}
\address{Department of Mathematics, Faculty of Science Division I, Tokyo University of Science, 1-3 Kagurazaka, Shinjuku-ku, Tokyo 162-8601, Japan}
\email{yoshikawa@rs.tus.ac.jp}
\hypersetup{
  pdftitle={Characters of prime order with isomorphic inductions},
  pdfauthor={Yuta Katayama and Sho Yoshikawa},
  pdfkeywords={extraspecial groups, induced characters, Galois embedding problems, arithmetic equivalence}
}

\begin{document}

\begin{abstract}
We study characters of prime order \(p\) over nontrivial, linearly disjoint Galois extensions of \(\Q\) whose inductions to the absolute Galois group of \(\Q\) are isomorphic. We show that the common induced representation has extraspecial image, of plus type for \(p=2\) and of exponent \(p\) for odd \(p\). For a given pair of fields, we give a local criterion for the existence of such characters and classify the resulting pairs of characters up to simultaneous twist. For a fixed induced representation, we count the fields and characters from which it can be induced. In the quadratic case we also count elliptic curves with the same \(L\)-function as a given twist of the base change of a non-CM curve over \(\Q\), up to isogeny over each field.
\end{abstract}

\maketitle

\section{Introduction}

Two number fields \(K\) and \(K'\) are called arithmetically equivalent if \(\zeta_K(s)=\zeta_{K'}(s)\) (see Gassmann \cite{Gassmann} and Perlis \cite{Perlis}). This condition has an equivalent formulation in terms of induced representations. Write \(G_F\) for the absolute Galois group of a field \(F\), and take all number fields inside a fixed algebraic closure \(\overline{\Q}\). Artin formalism identifies \(\zeta_K(s)\) with the \(L\)-function of the permutation representation \(\Ind_{G_K}^{G_{\Q}}\mathbf{1}\). By the Chebotarev density theorem, this \(L\)-function determines the character of the representation. It follows that
\[
\zeta_K(s)=\zeta_{K'}(s)
\quad\Longleftrightarrow\quad
\Ind_{G_K}^{G_{\Q}}\mathbf{1}
 \simeq \Ind_{G_{K'}}^{G_{\Q}}\mathbf{1}.
\]

More generally, for continuous finite-order characters \(\chi\) of \(G_K\) and \(\chi'\) of \(G_{K'}\), the same argument gives \(L(s,\chi)=L(s,\chi')\) if and only if
\begin{equation}\label{eq:induction}
\Ind_{G_K}^{G_{\Q}}\chi \simeq \Ind_{G_{K'}}^{G_{\Q}}\chi'.
\end{equation}
Ishii \cite[Theorem~3.1]{Ishii} gave a sufficient condition for such coincidences over cyclic extensions of a common base field. For cyclic fields of prime degree \(p\), Katayama and Kida \cite[Theorem~1.1]{KatayamaKida} relate multiple induction to isoclinism with the Heisenberg group of order \(p^3\) under an abelian normal subgroup hypothesis. Katayama \cite[Theorem~3.1]{Katayama} constructs coincident inductions in degree \(p^m\) from groups isoclinic to extraspecial \(p\)-groups.

Li and Rudnick study this equality of \(L\)-functions under the name \emph{pair arithmetical equivalence}. For a finite-order character of a quadratic field that differs from its Galois conjugate, they show that the same representation can be induced from a second quadratic field precisely when the ratio of the character to its conjugate is quadratic. In that case the common induction has projective image the Klein four group, and its image in \(\GL_2(\C)\) is an extension of the Klein four group by a cyclic center \cite[Theorems~2.2 and~2.4]{LiRudnick}.

In a related direction, Kida, Matsukawa, and Watanabe \cite[Theorem~1.2 and Section~5.2]{KMW} study irreducible characters induced from distinct maximal normal subgroups in the setting of Camina triples. They also discuss extraspecial groups, whose faithful irreducible characters can be induced from maximal abelian subgroups.

One can ask an analogous question for elliptic curves. We call \(E/K\) and \(E'/K'\) \emph{arithmetically equivalent} if
\[
L(s,E)=L(s,E').
\]
For example, let \(E_0/\Q\) be an elliptic curve, and write \(E_{0,F}^{(\psi)}\) for the twist of its base change to \(F\) by a quadratic character \(\psi\) of \(G_F\). If quadratic characters \(\chi,\chi'\) satisfy \eqref{eq:induction}, then Artin formalism gives the equality (see Proposition~\ref{prop:twist-L})
\[
L(s,E_{0,K}^{(\chi)})=L(s,E_{0,K'}^{(\chi')}).
\]
Chida, Ito, and Yoshikawa proved a converse for linearly disjoint number fields \(K,K'\) and non-CM curves \(E/K,E'/K'\) (see Chida \cite[Theorem~1.2]{Chida}). More precisely, if \(L(s,E)=L(s,E')\), there are an elliptic curve \(E_0/\Q\) and quadratic characters \(\chi,\chi'\) satisfying \eqref{eq:induction} such that
\[
E\sim_K E_{0,K}^{(\chi)},\qquad
E'\sim_{K'} E_{0,K'}^{(\chi')},
\]
where \(\sim_F\) denotes isogeny over \(F\). For such fields, the existence
of an arithmetically equivalent non-CM pair reduces to finding quadratic
characters satisfying \eqref{eq:induction} (see Section~\ref{sec:elliptic}).
This leads us to ask which pairs of linearly disjoint Galois fields
admit such characters. We study the same question for characters of
arbitrary prime order \(p\).

For finite-order characters, \eqref{eq:induction} can be studied in a finite group. Choose a finite Galois extension \(L/\Q\) containing \(KK'\) such that both characters are trivial on \(G_L\). Put
\[
G=\Gal(L/\Q),\qquad H=\Gal(L/K),\qquad H'=\Gal(L/K').
\]
Viewing \(\chi,\chi'\) as characters of \(H,H'\), respectively, we can write \eqref{eq:induction} as \(\Ind_H^G\chi\simeq\Ind_{H'}^G\chi'\). For Galois extensions \(K,K'/\Q\), linear disjointness is equivalent to \(K\cap K'=\Q\). Thus the case of linearly disjoint Galois fields corresponds to \(H,H'\) normal with \(HH'=G\).

When \(H,H'\) are proper normal subgroups with \(HH'=G\), we show that
the image of a common induction from characters of order \(p\) is an
extraspecial \(p\)-group, whose center, derived subgroup, and Frattini
subgroup coincide and have order \(p\). Our first result specifies the
type of this group and the structure of the inducing subgroups. Write
\(\mu_p\subset\C^\times\) for the \(p\)-th roots of unity. An extraspecial
\(2\)-group of plus type is a central product of copies of the dihedral
group \(D_8\) of order eight.

\begin{theorem}\label{thm:groups}
Let \(H,H'\) be proper normal subgroups of a finite group \(G\) with \(HH'=G\), and let \(\chi:H\to\mu_p\) and \(\chi':H'\to\mu_p\) be characters. If
\[
\rho=\Ind_H^G\chi\simeq\Ind_{H'}^G\chi'
\]
is faithful, then \(\rho\) is irreducible and \(G\) is an extraspecial \(p\)-group with
\[
H\cap H'=Z(G)=[G,G].
\]
Both \(H\) and \(H'\) are elementary abelian maximal abelian subgroups. The restrictions of \(\chi,\chi'\) to \(Z(G)\) agree and are nontrivial. The group \(G\) is of plus type if \(p=2\) and of exponent \(p\) if \(p\) is odd.

Conversely, an extraspecial \(p\)-group of the indicated type has elementary abelian maximal abelian subgroups \(H,H'\) with \(HH'=G\). Every nontrivial character \(\lambda:Z(G)\to\mu_p\) extends to characters of order \(p\) on \(H\) and \(H'\), and those extensions give isomorphic faithful inductions. More generally, for any extraspecial \(p\)-group \(G\) of order \(p^{2m+1}\), any complex linear extension of \(\lambda\) to a maximal abelian subgroup induces the unique irreducible representation \(\rho_\lambda\) with central character \(\lambda\). It is faithful, with character
\[
\operatorname{tr}\rho_\lambda(g)=
\begin{cases}
p^m\lambda(g), & g\in Z(G),\\
0, & g\notin Z(G).
\end{cases}
\]
\end{theorem}

The character calculation used in the converse is already known and is given, for example, by Katayama \cite[Section~2.2 and proof of Theorem~3.1]{Katayama}.

Theorem~\ref{thm:groups} gives the following arithmetic formulation.

\begin{corollary}\label{cor:arithmetic-groups}
Let \(K,K'\) be nontrivial finite Galois extensions of \(\Q\) with \(K\cap K'=\Q\). There exist characters of order \(p\) satisfying \eqref{eq:induction} if and only if there is a finite Galois extension \(L/\Q\) containing \(KK'\) with the following properties:
\begin{enumerate}
\item \(G=\Gal(L/\Q)\) is extraspecial, of plus type for \(p=2\) and of exponent \(p\) for odd \(p\).
\item \(H=\Gal(L/K)\) and \(H'=\Gal(L/K')\) are elementary abelian maximal abelian subgroups.
\end{enumerate}
Every common induction cuts out such an \(L\). For any such \(L\) one has \(L^{Z(G)}=KK'\). If \(|G|=p^{2m+1}\), then
\(\Gal(K/\Q)\simeq\Gal(K'/\Q)\simeq(\mathbb{Z}/p\mathbb{Z})^m\).
\end{corollary}

Fix nontrivial finite Galois extensions \(K,K'/\Q\) with \(K\cap K'=\Q\). We want to decide whether these particular fields admit characters of order \(p\) satisfying \eqref{eq:induction}. Corollary~\ref{cor:arithmetic-groups} reduces this question to an embedding problem. We seek a Galois extension \(L/\Q\) containing \(KK'\) whose group is extraspecial of the type in Theorem~\ref{thm:groups}. The subgroups \(\Gal(L/K)\) and \(\Gal(L/K')\) must be elementary abelian maximal abelian subgroups. The corollary also shows that \(A_1=\Gal(K/\Q)\) and \(A_2=\Gal(K'/\Q)\) must be elementary abelian of the same order \(p^m\).

Assume that the groups have this form, and let \(\pi_i:G_{\Q}\to A_i\) be the quotient maps. Under the restriction isomorphism \(\Gal(KK'/\Q)\simeq A_1\oplus A_2\),
the subgroups \(\Gal(KK'/K')\) and \(\Gal(KK'/K)\) correspond to
\(A_1\oplus 0\) and \(0\oplus A_2\), respectively. The desired Galois
group is a central extension of \(A_1\oplus A_2\) by \(\Fp\) that
splits over these two coordinate subgroups. As we show in Section~\ref{sec:embedding}, such an extension is determined by a bilinear pairing \(b:A_1\times A_2\to\Fp\). The pairing is \emph{perfect} if \(x\mapsto b(x,-)\) is an isomorphism \(A_1\to A_2^\vee\), where \(A_i^\vee=\Hom_{\Fp}(A_i,\Fp)\).

Write \(b=\sum_j\alpha_j\otimes\beta_j\) in \(A_1^\vee\otimes_{\Fp} A_2^\vee\), so \(b(x,y)=\sum_j\alpha_j(x)\beta_j(y)\). Define
\begin{equation}\label{eq:cup-map}
\mathcal C_{K,K'}(b)
  =\sum_j\pi_1^*\alpha_j\smile\pi_2^*\beta_j
  \qquad\text{in }H^2(G_{\Q},\Fp).
\end{equation}
Here \(\pi_i^*\) denotes composition with \(\pi_i\) on characters. We use continuous group cohomology with trivial coefficients \(\Fp\). By bilinearity of the cup product, \(\mathcal C_{K,K'}(b)\) depends only on \(b\).
The following theorem describes the obstruction to solving this embedding problem in terms of the classes \(\mathcal C_{K,K'}(b)\).

\newcommand{\fieldcriterionstatement}{%
Let \(K,K'\) be nontrivial finite Galois extensions of \(\Q\) with \(K\cap K'=\Q\). There exist characters of order \(p\) satisfying \eqref{eq:induction} if and only if \(A_1,A_2\) are elementary abelian of the same order \(p^m\) and there is a perfect pairing \(b:A_1\times A_2\to\Fp\) with \(\mathcal C_{K,K'}(b)=0\).

Any choice of isomorphism \(\Fp\simeq\mu_p\) gives a bijection between the pairs of order-\(p\) characters satisfying \eqref{eq:induction}, up to simultaneous twist by a character \(\eta:G_{\Q}\to\mu_p\), and the perfect pairings \(b\) with \(\mathcal C_{K,K'}(b)=0\).}

\begin{theorem}\label{thm:fields}
\fieldcriterionstatement
\end{theorem}

The first assertion follows from the standard cohomological criterion
for central embedding problems \cite[Proposition~3.5.9]{NSW}, applied to the
extensions arising from Corollary~\ref{cor:arithmetic-groups}.
A simultaneous twist replaces \((\chi,\chi')\) by \((\chi\,\eta|_{G_K},\chi'\,\eta|_{G_{K'}})\). For \(m=1\), if a pair exists there are \(p-1\) classes. Proposition~\ref{prop:tame} gives a local test for the vanishing of \(\mathcal C_{K,K'}(b)\).

\newcommand{\brauercriterionstatement}[1]{%
For \(p=2\) and fields as in Theorem~\ref{thm:fields}, characters of order two satisfying \eqref{eq:induction} exist if and only if there are generators
\[
K=\Q(\sqrt{u_1},\ldots,\sqrt{u_m}),\qquad
K'=\Q(\sqrt{v_1},\ldots,\sqrt{v_m})
\]
with independent square classes such that
\begin{equation}#1
\sum_{i=1}^m(u_i,v_i)_{\Q}=0
\qquad\text{in }\Br(\Q)[2].
\end{equation}
Here \((u,v)_{\Q}\) denotes the Brauer class of the quaternion algebra with parameters \(u,v\).}

\Needspace{8\baselineskip}
\begin{corollary}\label{cor:brauer}
\brauercriterionstatement{\label{eq:brauer}}
\end{corollary}

For two quadratic fields, \eqref{eq:brauer} is the norm condition that \(v_1\) be a norm from \(\Q(\sqrt{u_1})\). For biquadratic fields the summands in \eqref{eq:brauer} can cancel even when no choice of generators makes them vanish individually (Example~\ref{ex:cancellation}).

Theorem~\ref{thm:fields} concerns two prescribed fields. Proposition~\ref{prop:count} instead fixes one field and one inducing character and counts all fields and characters giving the same induction, as well as the fields linearly disjoint from the one fixed. Corollary~\ref{cor:count-elliptic} gives the associated count of elliptic curves up to isogeny.

The paper is organized as follows. Section~\ref{sec:forms} reviews the
symplectic and quadratic forms attached to extraspecial groups, and
Section~\ref{sec:proof-groups} proves Theorem~\ref{thm:groups} and
Corollary~\ref{cor:arithmetic-groups}. Section~\ref{sec:embedding} proves
Theorem~\ref{thm:fields} and Corollary~\ref{cor:brauer}, gives local
criteria and examples, and counts the inducing fields of a fixed
representation. Section~\ref{sec:elliptic} applies these results to
quadratic twists of elliptic curves.

\section{Extraspecial groups and their forms}\label{sec:forms}

For an extraspecial group \(G\), the commutators and \(p\)-th powers of elements are encoded by forms on \(G/Z(G)\). We use these forms to describe the elementary abelian maximal abelian subgroups that occur in our induction problem. See Huppert \cite[Chapter~III, Section~13]{Huppert} and Katayama \cite[Proposition~2.5]{Katayama} for extraspecial groups, and Arf \cite{Arf} and Taylor \cite{Taylor} for the quadratic forms.

\begin{definition}
A finite \(p\)-group \(G\) is \emph{extraspecial} if \(Z(G)=[G,G]=\Phi(G)\) has order \(p\), where the Frattini subgroup \(\Phi(G)\) is the intersection of the maximal proper subgroups. For extraspecial \(p\)-groups \(G_1,\ldots,G_r\) with chosen central generators \(z_i\), their \emph{central product} is
\[
G_1*\cdots*G_r
 =\Bigl(\prod_{i=1}^r G_i\Bigr)\big/
   \bigl\langle z_i z_1^{-1}:2\le i\le r\bigr\rangle .
\]
An extraspecial \(2\)-group is of \emph{plus type} if it is a central product of copies of \(D_8\), and of \emph{minus type} if it is a central product of \(Q_8\) with zero or more copies of \(D_8\). Here \(Q_8\) is the quaternion group of order eight.
\end{definition}

\begin{lemma}\label{lem:extraspecial-criterion}
Let \(G\) be a finite nonabelian \(p\)-group with center \(Z\) of order \(p\). If \(G/Z\) is elementary abelian, then \(G\) is extraspecial.
\end{lemma}

\begin{proof}
For any finite \(p\)-group, \(\Phi(G)=G^p[G,G]\), where \(G^p=\langle x^p:x\in G\rangle\). Indeed, every maximal subgroup has index \(p\) and contains \(G^p[G,G]\). The quotient by \(G^p[G,G]\) is elementary abelian, and its maximal subgroups intersect trivially. Under the hypotheses of the lemma, \(1\ne[G,G]\subseteq Z\) and \(G^p\subseteq Z\). Hence \([G,G]=Z=\Phi(G)\).
\end{proof}

In the central product the images of the \(z_i\) coincide, and the quotient map is injective on each factor. If the image of \((g_i)_i\) is central, then \([g_i,h]=1\) for every \(h\in G_i\), by this injectivity. Thus the center has order \(p\) and the quotient by the center is \(\bigoplus_i G_i/Z(G_i)\). Lemma~\ref{lem:extraspecial-criterion} shows that the central product is extraspecial.

\begin{definition}\label{def:forms}
Let \(G\) be extraspecial, let \(z\) generate \(Z=Z(G)\), and put \(V=G/Z\). Write \(\bar x=xZ\) and use \([x,y]=xyx^{-1}y^{-1}\). The \emph{commutator form} \(B:V\times V\to\Fp\) and the \emph{power map} \(P:V\to\Fp\) are defined by
\[
[x,y]=z^{B(\bar x,\bar y)},\qquad x^p=z^{P(\bar x)}.
\]
For \(p=2\) we write \(q_G=P\).
\end{definition}

Since \(Z\) is central of order \(p\) and \(V\) is elementary abelian, the two maps are well defined. The commutator identities for a group of class two make \(B\) alternating and bilinear. Its radical is zero: if \(B(\bar x,\bar y)=0\) for all \(\bar y\), then \(x\in Z\). Thus \((V,B)\) is a symplectic space over \(\Fp\), of even dimension \(2m\) when \(|G|=p^{2m+1}\).

\begin{definition}
A subspace \(U\) of a symplectic space with form \(B\) is \emph{isotropic} if \(B|_{U\times U}=0\). It is a \emph{Lagrangian} if it is maximal isotropic.
\end{definition}

In a symplectic space of dimension \(2m\), an isotropic \(U\) satisfies \(U\subseteq U^\perp\) and \(\dim U+\dim U^\perp=2m\). If \(U\subsetneq U^\perp\), then for \(v\in U^\perp\setminus U\) the subspace \(U+\Fp v\) is still isotropic. Hence \(U\) is Lagrangian precisely when \(U=U^\perp\), or equivalently when \(\dim U=m\). Every Lagrangian has a Lagrangian complement. To see this, start with a basis \(e_1,\ldots,e_m\) of \(U\) and choose \(f_j\) with \(B(e_i,f_j)=\delta_{ij}\). Successively replace each \(f_j\) by \(f_j+\sum_{i<j}B(f_i,f_j)e_i\), using the already adjusted \(f_i\). The \(f_j\) then have the same pairings with the \(e_i\) and are pairwise orthogonal, so they span the required complement.

Every maximal abelian subgroup contains \(Z\), and every subgroup containing \(Z\) is normal since \(V\) is abelian. If \(\pi:G\to V\) is the quotient map, then
\[
\pi^{-1}(U)\text{ is abelian}\ \Longleftrightarrow\ B|_{U\times U}=0.
\]
In particular the maximal abelian subgroups are the inverse images of Lagrangians. Moreover, an abelian inverse image is elementary abelian precisely when \(P|_U=0\). These conditions distinguish, for example, the Klein four subgroups of \(D_8\) from its cyclic subgroup of order four, on which a character nontrivial on the center has order four.

For odd \(p\), the class-two identity
\[
(xy)^p=x^p y^p[y,x]^{\binom p2}
\]
gives \(P(\bar x+\bar y)=P(\bar x)+P(\bar y)\), since \(p\mid\binom p2\). Thus \(P\) is linear. If \(U,U'\) are complementary Lagrangians with elementary abelian inverse images, then \(P|_U=P|_{U'}=0\), hence \(P=0\) and \(G\) has exponent \(p\). Conversely, if \(G\) has exponent \(p\), the inverse image of every Lagrangian is elementary abelian, including those of any pair of complementary Lagrangians.

\subsection{The quadratic form in characteristic two}

For \(p=2\) the commutator term in the power identity need not vanish. The map \(q_G\) records which lifts square to \(1\), so we use its quadratic form, as well as the commutator form, to detect elementary abelian subgroups.

\begin{definition}
A \emph{quadratic form} on a finite-dimensional \(\Ftwo\)-vector space \(V\) is a map \(q:V\to\Ftwo\) with \(q(0)=0\) for which
\[
B_q(v,w)=q(v+w)+q(v)+q(w)
\]
is bilinear. The alternating bilinear form \(B_q\) is the \emph{polarization} of \(q\). The form \(q\) is \emph{nondegenerate} if \(B_q\) is nondegenerate, and a subspace \(U\) is \emph{totally singular} if \(q|_U=0\).

A \emph{hyperbolic plane} has a basis \(e,f\) with \(B_q(e,f)=1\) and \(q(e)=q(f)=0\). A quadratic space is \emph{hyperbolic} if it is an orthogonal sum of hyperbolic planes. A plane is \emph{anisotropic} if \(q\) is nonzero on every nonzero vector.
\end{definition}

Over \(\Ftwo\), a nondegenerate quadratic plane is either hyperbolic or anisotropic. If \(q(e)=0\) for some nonzero \(e\), choose \(f\) with \(B_q(e,f)=1\). Then \(e\) and \(f+q(f)e\) form a hyperbolic basis.

In an extraspecial \(2\)-group, \([y,x]=[x,y]^{-1}=[x,y]\), so
\[
(xy)^2=x^2y^2[x,y],\qquad
q_G(\bar x+\bar y)=q_G(\bar x)+q_G(\bar y)+B(\bar x,\bar y).
\]
Thus \(q_G\) is a nondegenerate quadratic form with polarization \(B\).

\begin{lemma}\label{lem:singular-lagrangians}
Let \(G\) be an extraspecial \(2\)-group. Under \(H\mapsto H/Z(G)\), the elementary abelian maximal abelian subgroups of \(G\) correspond exactly to the totally singular Lagrangians of \((G/Z(G),q_G)\).
\end{lemma}

\begin{proof}
The maximal abelian condition corresponds to being Lagrangian for \(B\), and the inverse image has exponent two precisely when \(q_G\) vanishes on that Lagrangian.
\end{proof}

To decide when a totally singular Lagrangian exists, we use the Arf invariant.

\begin{definition}\label{def:arf}
Let \(q\) be a nondegenerate quadratic form on a space of dimension \(2m\). Choose a symplectic basis consisting of vectors \(e_1,\ldots,e_m\) and \(f_1,\ldots,f_m\), with \(B_q(e_i,f_j)=\delta_{ij}\). The \emph{Arf invariant} is \(\Arf(q)=\sum_i q(e_i)q(f_i)\) in \(\Ftwo\).
\end{definition}

\begin{lemma}\label{lem:arf}
The Arf invariant is independent of the symplectic basis and is additive under orthogonal direct sums.
\end{lemma}

\begin{proof}
The planes spanned by the \(e_i,f_i\) are pairwise orthogonal, and on the \(i\)-th plane
\[
q(ae_i+bf_i)=a q(e_i)+b q(f_i)+ab\qquad(a,b\in\Ftwo).
\]
For \(u,v\in\Ftwo\) the sum of \((-1)^{au+bv+ab}\) over \(b\in\Ftwo\) is zero unless \(a=v\), in which case it equals \(2(-1)^{uv}\). Thus the Gauss sum factors as
\[
\begin{aligned}
\sum_{x\in V}(-1)^{q(x)}
 &=\prod_{i=1}^m\ \sum_{a,b\in\Ftwo}(-1)^{a q(e_i)+b q(f_i)+ab}\\
 &=2^m(-1)^{\Arf(q)},
\end{aligned}
\]
where \(\dim V=2m\).
The sum on the left is independent of the choice of symplectic basis. For an orthogonal direct sum the Gauss sums multiply, and the factors \(2^m\) multiply as well. This proves additivity of \(\Arf\).
\end{proof}

\begin{example}
A hyperbolic plane has Arf invariant zero, as is seen by using a hyperbolic basis. An anisotropic plane has Arf invariant one, since both vectors of any symplectic basis have value one.
\end{example}

\begin{proposition}\label{prop:arf}
A nondegenerate quadratic space over \(\Ftwo\) is hyperbolic if and only if its Arf invariant is zero, or equivalently, if it has a totally singular Lagrangian. Every totally singular Lagrangian has a totally singular Lagrangian complement.
\end{proposition}

\begin{proof}
A symplectic basis decomposes the space into orthogonal hyperbolic or anisotropic planes. Let \(e_i,f_i\) be symplectic bases of two orthogonal anisotropic planes. The vectors \(u=e_1+e_2\) and \(v=f_1+e_2\) satisfy \(q(u)=q(v)=0\) and \(B_q(u,v)=1\), so they span a hyperbolic plane. By additivity, its orthogonal complement in the sum of the two anisotropic planes has Arf invariant \(1+1-0=0\), so that complement is also a hyperbolic plane. Since each anisotropic plane contributes one to the Arf invariant and each hyperbolic plane contributes zero, there is an even number of anisotropic planes precisely when the invariant vanishes. In that case the planes can be paired and replaced by hyperbolic planes.

In a hyperbolic decomposition, the first basis vectors of the planes span a totally singular Lagrangian. Conversely, let \(U\) be a totally singular Lagrangian with basis \(e_1,\ldots,e_m\). Choose a Lagrangian complement with basis \(f_1,\ldots,f_m\) dual to the \(e_i\) under \(B_q\). Replacing \(f_i\) by \(f_i+q(f_i)e_i\) makes it singular and preserves all symplectic pairings, as well as its image modulo \(U\). The resulting \(f_i\) span a totally singular complement and together with the \(e_i\) give a hyperbolic basis.
\end{proof}

For \(q_G\), this decomposition into planes gives the central factors of \(G\).

\begin{corollary}\label{cor:plus-type}
An extraspecial \(2\)-group \(G\) is of plus type if \(\Arf(q_G)=0\) and of minus type if \(\Arf(q_G)=1\). These are the only two types, and \(Q_8*Q_8\simeq D_8*D_8\).
\end{corollary}

\begin{proof}
Take a symplectic basis adapted to an orthogonal decomposition into planes, and lift the two basis vectors of each plane to \(x,y\in G\). The group \(\langle x,y\rangle\) has order eight: its image modulo \(Z(G)=\langle z\rangle\) is the plane, and \([x,y]=z\). It is \(D_8\) if the plane is hyperbolic (\(x^2=y^2=1\)) and \(Q_8\) if it is anisotropic (\(x^2=y^2=z\)). The factors for different planes commute and generate \(G\). Their central product maps onto \(G\) and has the same order, so the map is an isomorphism.

Conversely, the form on a central product is the orthogonal sum of the forms on its factors. A reflection in \(D_8\) projects to a nonzero vector of value zero, so the corresponding plane is hyperbolic. Every element of \(Q_8\) outside its center has order four, so its plane is anisotropic. In \(Q_8*Q_8\), the two anisotropic planes can be replaced by two hyperbolic planes as in the proof of Proposition~\ref{prop:arf}. This gives \(Q_8*Q_8\simeq D_8*D_8\). Pairing the quaternion factors in any central product now gives the two stated types, according to the value of the Arf invariant.
\end{proof}

\Needspace{7\baselineskip}
\section[Proofs of the group theorem and its corollary]{Proofs of Theorem~\ref{thm:groups} and Corollary~\ref{cor:arithmetic-groups}}\label{sec:proof-groups}

Recall that \(H,H'\) are proper normal subgroups of \(G\) with \(HH'=G\), and that \(\chi,\chi'\) take values in \(\mu_p\). Write \(Z=Z(G)\). The product condition allows us to compare the two inductions on \(H\cap H'\) by the Mackey formula.

\begin{proof}[Proof of Theorem~\ref{thm:groups}]
For the forward implication, let \(\rho\) be the common faithful induction and put \(J=H\cap H'\).
There is just one \((H,H')\)-double coset. The Mackey inner product formula \cite[Sections~7.2--7.4]{SerreFinite} therefore gives
\[
\langle\rho,\rho\rangle_G
 =\bigl\langle\chi|_J,\chi'|_J\bigr\rangle_J.
\]
The left-hand side is positive and the right-hand side is at most \(1\), since the two restricted characters are linear. Hence both sides equal \(1\): \(\rho\) is irreducible and \(\chi|_J=\chi'|_J\). Neither inducing character is trivial, since the induction of a trivial character from a proper subgroup contains the trivial representation and has degree greater than one.

As \(H\) is normal, it acts diagonally in the coset basis of \(\Ind_H^G\chi\), with entries in \(\mu_p\). Faithfulness gives an embedding \(H\hookrightarrow\mu_p^{[G:H]}\), so \(H\) is elementary abelian. The same argument applies to \(H'\). The quotients \(G/H\simeq H'/J\) and \(G/H'\simeq H/J\) are abelian, so \([G,G]\subseteq J\). Every element of \(J\) commutes with both \(H\) and \(H'\), hence \(J\subseteq Z\).

By Schur's lemma \(Z\) acts by scalars. The matrices of \(\rho\) are monomial with nonzero entries in \(\mu_p\), so faithfulness embeds \(Z\) in \(\mu_p\). Since \(\rho\) is irreducible of degree \([G:H]>1\), the group \(G\) is nonabelian. It follows that
\[
1\ne [G,G]\subseteq J\subseteq Z,\qquad
|Z|=p,
\]
and \([G,G]=J=Z\). On \(Z\) the characters \(\chi,\chi'\) both give the scalar by which \(Z\) acts on \(\rho\), so their common restriction is nontrivial. The group \(G\) has \(p\)-power order by \(|G|=|H||H'|/|J|\), and
\[
V=G/Z=U\oplus U',
\qquad U=H/Z,\qquad U'=H'/Z
\]
is elementary abelian. Lemma~\ref{lem:extraspecial-criterion} now shows that \(G\) is extraspecial.

The commutator form \(B\) vanishes on \(U\times U\) and on \(U'\times U'\), since \(H,H'\) are abelian. An element of \(U\) orthogonal to \(U'\) is then orthogonal to all of \(V\), so it is zero, and the same holds with \(U,U'\) interchanged. Thus \(B|_{U\times U'}\) is a perfect pairing and \(\dim U=\dim U'=\tfrac12\dim V\). Both subspaces are Lagrangians, so \(H,H'\) are maximal abelian. Their elementary abelian property gives \(P|_U=P|_{U'}=0\). For odd \(p\), \(P\) is linear and \(V=U\oplus U'\), so \(P=0\) and \(G\) has exponent \(p\). For \(p=2\), \(q_G=P\), and \(U\) is a totally singular Lagrangian. Hence \(\Arf(q_G)=0\) by Proposition~\ref{prop:arf}, and \(G\) is of plus type by Corollary~\ref{cor:plus-type}.

Conversely, suppose \(G\) is extraspecial of the indicated type. For odd \(p\), the power map is zero, so the inverse images of two complementary Lagrangians in \(G/Z\) are elementary abelian. For \(p=2\), take complementary totally singular Lagrangians, which exist by Proposition~\ref{prop:arf} and Corollary~\ref{cor:plus-type}. In either case their inverse images \(H,H'\) are maximal abelian with \(HH'=G\), and every nontrivial \(\lambda:Z\to\mu_p\) extends to characters of order \(p\) on both.

For the character calculation, only the extraspecial property is needed. Let \(\theta\) be the character induced from a linear extension of \(\lambda\) to a maximal abelian subgroup \(A\). Such an extension exists since \(A\) is finite abelian. On \(Z\), the induced character is \(p^m\lambda\) because \(Z\) acts by \(\lambda\) and \([G:A]=p^m\). If \(g\notin Z\), nondegeneracy of \(B\) makes \(g\) conjugate to \(gz\) for a generator \(z\) of \(Z\). Thus \(\theta(g)=\theta(gz)=\lambda(z)\theta(g)\), and \(\theta(g)=0\). The inner product \(\langle\theta,\theta\rangle_G=|Z|p^{2m}/|G|=1\) proves irreducibility, and only \(1\) has character value \(p^m\), so the induction is faithful. Any irreducible representation with central character \(\lambda\) restricts to \(A\) with a constituent extending \(\lambda\); Frobenius reciprocity identifies it with this induction.
\end{proof}

\begin{proof}[Proof of Corollary~\ref{cor:arithmetic-groups}]
Suppose \eqref{eq:induction} holds, with common induction \(\rho\), and
let \(L/\Q\) be the finite Galois extension cut out by \(\rho\).
In each coset basis, \(\ker\rho\) fixes the identity coset and acts
trivially on its line, so \(\ker\rho\subseteq\ker\chi\cap\ker\chi'\).
Thus \(KK'\subseteq L\), and the two characters descend to \(H,H'\) with
isomorphic faithful inductions to \(G\). These subgroups are proper and
normal, and \(HH'=G\) since \(K\cap K'=\Q\). Theorem~\ref{thm:groups}
gives (1) and (2).

Conversely, given such an \(L\), extend a nontrivial character
\(\lambda:Z(G)\to\mu_p\) to each of the elementary abelian groups
\(H,H'\). Both extensions induce \(\rho_\lambda\) by Theorem~\ref{thm:groups},
so their inflations satisfy \eqref{eq:induction}.

For any such \(L\), the two maximal abelian subgroups contain \(Z(G)\)
and have index \(p^m\). Thus \(G/H\) and \(G/H'\) are elementary abelian
quotients of \(G/Z(G)\) of order \(p^m\). Since \(K\) and \(K'\) are
linearly disjoint, \(KK'\) has degree \(p^{2m}\) over \(\Q\) and lies
in \(L^{Z(G)}\), which has the same degree.
\end{proof}

\Needspace{7\baselineskip}
\section{Field pairs and their inducing characters}\label{sec:embedding}

For two fixed nontrivial, linearly disjoint Galois extensions \(K,K'/\Q\),
we use the embedding problem from Corollary~\ref{cor:arithmetic-groups}
to decide when characters of order \(p\) satisfy \eqref{eq:induction}.
We then count the inducing fields of a fixed representation.

\subsection{The central extension and its obstruction}

By Corollary~\ref{cor:arithmetic-groups}, we may assume that
\(A_1=\Gal(K/\Q)\) and \(A_2=\Gal(K'/\Q)\) are elementary abelian
\(p\)-groups of the same order. Put \(A=A_1\oplus A_2\) and let
\(\pi=(\pi_1,\pi_2):G_{\Q}\twoheadrightarrow A\) be restriction to \(KK'\)
under the identification \(\Gal(KK'/\Q)\simeq A\). We seek a central extension
\[
1\longrightarrow \Fp\longrightarrow G\xrightarrow{r} A\longrightarrow 1
\]
that splits over \(A_1\oplus 0\) and \(0\oplus A_2\) and satisfies
\(Z(G)=\ker r\). For each such extension, the embedding problem is to
find a continuous surjective lift \(\widetilde\pi:G_{\Q}\twoheadrightarrow G\)
with \(r\circ\widetilde\pi=\pi\).

We first classify the extensions with the stated splitting property.
Two such extensions are equivalent if there is an isomorphism of their
middle groups inducing the identity on \(\Fp\) and on \(A\).

\begin{lemma}\label{lem:pairing-extension}
Let \(A_1,A_2\) be nonzero finite-dimensional \(\Fp\)-vector spaces of
the same dimension, and put \(A=A_1\oplus A_2\). Consider central extensions of \(A\) by \(\Fp\) that
split over both coordinate subgroups. Their equivalence classes are in
bijection with bilinear pairings \(b:A_1\times A_2\to\Fp\). The extension
corresponding to \(b\) is represented by \(G_b=A_1\times A_2\times\Fp\)
with multiplication
\begin{equation}\label{eq:central-product-law}
(x,y,t)(x',y',t')
 =(x+x',\,y+y',\,t+t'+b(x,y')).
\end{equation}
The commutator of lifts of \((x,y)\) and \((x',y')\) has center
coordinate
\begin{equation}\label{eq:omega}
\omega_b\bigl((x,y),(x',y')\bigr)=b(x,y')-b(x',y).
\end{equation}
For odd \(p\), \(G_b\) has exponent \(p\). For \(p=2\), set
\(q_b(x,y)=b(x,y)\). Every lift of \((x,y)\) then has square
\((0,0,q_b(x,y))\).

The group \(G_b\) is extraspecial with center equal to the kernel
precisely when \(b\) is perfect. In this case the inverse images of the
two factors are elementary abelian maximal abelian subgroups, and
for \(p=2\) the group \(G_b\) is of plus type.
\end{lemma}

\begin{proof}
Let \(z\) be the image of \(1\in\Fp\) in the kernel of the extension.
Choose homomorphic sections \(s_1,s_2\) of the restrictions to the two
factors. Since the quotient is abelian and the kernel is central, the
commutator \([s_1(x),s_2(y)]\) is a power \(z^{b(x,y)}\) independent of
the chosen lifts. The commutator identities for central commutators
make \(b\) additive in each variable, hence bilinear over \(\Fp\).

To compute the product, represent \((x,y,t)\) by \(z^t s_2(y)s_1(x)\).
The identity
\(s_1(x)s_2(y')=z^{b(x,y')}s_2(y')s_1(x)\) gives
\[
s_2(y)s_1(x)s_2(y')s_1(x')
 =z^{b(x,y')}s_2(y+y')s_1(x+x').
\]
This gives \eqref{eq:central-product-law}. Conversely, that law is
associative by bilinearity of \(b\), and the maps
\(x\mapsto(x,0,0)\) and \(y\mapsto(0,y,0)\) give the two splittings.
Thus the pairing recovers the extension with its prescribed kernel
and quotient.

Comparing the two orders of multiplication gives \eqref{eq:omega}.
A lift of \((x,y)\) is central exactly when \(b(x,y')=0\) for every
\(y'\in A_2\) and \(b(x',y)=0\) for every \(x'\in A_1\). The center is
therefore the kernel precisely when \(b\) is perfect. In this case
\(G_b\) is nonabelian, and Lemma~\ref{lem:extraspecial-criterion} shows
that it is extraspecial. The two factors are isotropic and have half
the dimension of \(A\), so their elementary abelian inverse images
are maximal abelian.

For odd \(p\), \((x,y,t)^p=(0,0,\binom p2 b(x,y))=1\) by
\eqref{eq:central-product-law}. For \(p=2\), the same law gives
\((x,y,t)^2=(0,0,b(x,y))\). The form
\(q_b\) vanishes on the two factors. When \(b\) is perfect, either
factor is a totally singular Lagrangian, so \(G_b\) is of plus type by
Proposition~\ref{prop:arf} and Corollary~\ref{cor:plus-type}.
\end{proof}

\begin{lemma}\label{lem:lift-obstruction}
With \(A\) and \(b\) as in Lemma~\ref{lem:pairing-extension}, write
\(b=\sum_j\alpha_j\otimes\beta_j\) and let \(\operatorname{pr}_i:A\to A_i\)
be the projections. The class of the extension \(G_b\) is
\[
e_b=\sum_j(\alpha_j\circ\operatorname{pr}_1)\smile
            (\beta_j\circ\operatorname{pr}_2)
  \quad\text{in }H^2(A,\Fp).
\]
For a continuous homomorphism \(\pi:\Gamma\to A\) from a profinite
group, a continuous lift \(\widetilde\pi:\Gamma\to G_b\) exists if and
only if \(\pi^*e_b=0\) in \(H^2(\Gamma,\Fp)\). Any two lifts differ in
the center coordinate by a continuous character \(\Gamma\to\Fp\).
If \(b\) is perfect and \(\pi\) is surjective, every such lift is
surjective.
\end{lemma}

\begin{proof}
Write \(z=(0,0,1)\) and take the section \(s(a)=(x,y,0)\) for
\(a=(x,y)\in A\). Since \(s(a)s(a')\) and \(s(a+a')\) both map to
\(a+a'\), there is a unique \(c_b(a,a')\in\Fp\) such that
\(s(a)s(a')=z^{c_b(a,a')}s(a+a')\). The map \(c_b\) is the factor set
of \(s\). By \eqref{eq:central-product-law}, \(c_b(a,a')=b(x,y')\)
for \(a'=(x',y')\). Associativity gives the \(2\)-cocycle identity for
\(c_b\). Changing the section by a central factor \(z^{d(a)}\)
adds the coboundary of \(d\), so \([c_b]\) is the class of the
extension.

For trivial coefficients, the cup product of two degree-one cocycles
\(u,v\) on \(A\) is represented by \((a,a')\mapsto u(a)v(a')\).
Taking \(u=\alpha_j\circ\operatorname{pr}_1\) and
\(v=\beta_j\circ\operatorname{pr}_2\) and summing gives
\(c_b(a,a')=\sum_j\alpha_j(x)\beta_j(y')\). Thus \([c_b]=e_b\).

The pullback along \(\pi:\Gamma\to A\) is represented on \(\Gamma\) by
\[
(\pi^*c_b)(g,h)=c_b\bigl(\pi(g),\pi(h)\bigr)
               =b\bigl(\pi_1(g),\pi_2(h)\bigr),
\qquad \pi_i=\operatorname{pr}_i\circ\pi.
\]
A lift has the form \(\widetilde\pi(g)=(\pi(g),f(g))\), where
\(f:\Gamma\to\Fp\) is continuous. By \eqref{eq:central-product-law},
it is a homomorphism exactly when
\[
f(gh)-f(g)-f(h)=(\pi^*c_b)(g,h)\qquad(g,h\in\Gamma).
\]
The left side is the negative of the coboundary of \(f\). Hence \(f\)
exists exactly when the class \(\pi^*e_b\) vanishes. Subtracting the
equations for two lifts shows that the difference of their center
coordinates is a character. Adding any such character gives another
lift, in accordance with the action of \(H^1(\Gamma,\Fp)\) on
solutions \cite[Proposition~3.5.11]{NSW}.

Suppose now that \(b\) is perfect and that \(\pi\) is surjective.
The projection \(r:G_b\to A\) cannot split over all of \(A\), since a
splitting of this central extension would make \(G_b\) the direct
product of two abelian groups. If \(I\) is the image of a lift, then
\(r(I)=A\). If \(I\cap\ker r\) were trivial, the inverse of
\(r|_I:I\to A\) would give a splitting. Since \(\ker r\) has order
\(p\), it follows that \(I\) contains \(\ker r\), and consequently
\(I=G_b\).
\end{proof}

\begin{fieldcriterion}
\fieldcriterionstatement
\end{fieldcriterion}

\begin{proof}
When \(A_1,A_2\) are elementary abelian of order \(p^m\), put
\(A=A_1\oplus A_2\) and let \(\pi=(\pi_1,\pi_2):G_\Q\twoheadrightarrow A\)
be restriction to \(KK'\). By Lemma~\ref{lem:lift-obstruction}, the
obstruction to lifting \(\pi\) to \(G_b\) is \(\pi^*e_b\). Pulling
back the cup products in \(e_b\) gives
\(\pi^*e_b=\mathcal C_{K,K'}(b)\) by \eqref{eq:cup-map}.
Fix an isomorphism \(\iota:\Fp\to\mu_p\).

If \eqref{eq:induction} holds, let \(L\) be the fixed field of the
kernel of the common induction and \(G=\Gal(L/\Q)\). By
Corollary~\ref{cor:arithmetic-groups}, \(A_1,A_2\) have the required form
and \(L^{Z(G)}=KK'\), so the restriction map \(G\to A\) has kernel
\(Z(G)\). The inverse images of \(A_1\oplus 0\) and \(0\oplus A_2\) are \(\Gal(L/K')\)
and \(\Gal(L/K)\), respectively. They are elementary abelian, so
complements to \(Z(G)\) in these subgroups give sections over the
two factors.

Write \(\lambda\) for the common nontrivial central character from
Theorem~\ref{thm:groups}. Identify the center with \(\Fp\) via
\(\iota^{-1}\circ\lambda\). Lemma~\ref{lem:pairing-extension} gives the
corresponding perfect pairing \(b\). The quotient map
\(G_\Q\to\Gal(L/\Q)\simeq G_b\) lifts \(\pi\), so
\(\mathcal C_{K,K'}(b)=0\) by Lemma~\ref{lem:lift-obstruction}.

Conversely, let \(b\) be perfect with \(\mathcal C_{K,K'}(b)=0\).
Lemma~\ref{lem:lift-obstruction} gives a surjective lift
\(\widetilde\pi:G_\Q\to G_b\). Its kernel fixes a Galois extension
\(L/\Q\) with \(L^{Z(G_b)}=KK'\). The inverse images of
\(0\oplus A_2\) and \(A_1\oplus 0\) in \(G_b\) correspond to \(K\) and \(K'\),
respectively, and are elementary abelian maximal abelian subgroups by
Lemma~\ref{lem:pairing-extension}. Extend \(\iota\) from the center to
both subgroups and pull the extensions back to \(G_K,G_{K'}\) along
\(\widetilde\pi\). The resulting characters have order \(p\) and their
inductions agree by Theorem~\ref{thm:groups}.

To see how the choices affect the pair, let \(\eta:G_\Q\to\mu_p\)
be a continuous character. Adding \(\iota^{-1}\circ\eta\) to the
center coordinate of the lift multiplies both inducing characters by
the corresponding restriction of \(\eta\), while keeping the pairing
\(b\). For fixed \(b\), Lemma~\ref{lem:lift-obstruction} shows that all
changes of lift are of this form. With the lift fixed, two extensions
of \(\iota\) differ on each subgroup by a character of its quotient
by the center. The two quotient characters, on \(A_2\) and \(A_1\),
together give a single character of \(A=A_1\oplus A_2\) and hence
another simultaneous twist. This proves the asserted bijection.
\end{proof}

\subsection{Quaternion algebras and local criteria}

For \(p=2\) the obstruction can be computed in the Brauer group.
Recall that for a field \(F\) of characteristic different from two
and \(u\in F^\times\), the Kummer character
\(\kappa_u:G_F\to\Ftwo\) is defined by
\(\sigma(\sqrt u)=(-1)^{\kappa_u(\sigma)}\sqrt u\). The character
depends only on the square class of \(u\). The Kummer sequence
identifies \(H^1(G_F,\Ftwo)\) with \(F^\times/F^{\times2}\) by this
correspondence and \(H^2(G_F,\Ftwo)\) with \(\Br(F)[2]\). Under the
latter identification, \(\kappa_u\smile\kappa_v\) corresponds to
the Brauer class \((u,v)_F\) of the quaternion algebra with
parameters \(u,v\) \cite[Section~1.3.4]{CTSkorobogatov}.

\Needspace{11\baselineskip}
\begin{brauercriterion}
\brauercriterionstatement{\tag{\ref*{eq:brauer}}}
\end{brauercriterion}

\begin{proof}
By Theorem~\ref{thm:fields}, we may restrict to elementary abelian
\(2\)-extensions of the same degree. For generators as in the
statement, let \(\alpha_i\) be the character of \(A_1\) recording the
sign of \(\sqrt{u_i}\), and let \(\beta_j\) be the character of \(A_2\)
recording the sign of \(\sqrt{v_j}\). These characters form bases of
\(A_1^\vee,A_2^\vee\).
Since \((\pi_1^*\alpha_i)(\sigma)=\alpha_i(\sigma|_K)\) for
\(\sigma\in G_{\Q}\), the pullback \(\pi_1^*\alpha_i\) is the Kummer
character \(\kappa_{u_i}\). Similarly, \(\pi_2^*\beta_j=\kappa_{v_j}\). Conversely, a basis of \(A_1^\vee\)
gives a set of square roots generating \(K\), since the common kernel
of the pulled-back basis characters is \(G_K\). The same holds for
\(A_2^\vee\) and \(K'\). The square classes for the two bases together
are independent because \(K\cap K'=\Q\).

For fixed generators, write \(b=\sum_{i,j}c_{ij}\alpha_i\otimes\beta_j\).
Then the Brauer class corresponding to \(\mathcal C_{K,K'}(b)\)
is
\[
\sum_{i,j}c_{ij}(u_i,v_j)_\Q.
\]
To obtain the diagonal expression in \eqref{eq:brauer}, choose a
basis \(e_i\) of \(A_1\) and let \(\alpha_i\) be its dual basis.
If \(b\) is perfect, the characters \(\beta_i=b(e_i,-)\) form a
basis of \(A_2^\vee\), and \(b=\sum_i\alpha_i\otimes\beta_i\) in
these bases. Use the corresponding generators \(u_i,v_i\). In the
opposite direction, any two ordered sets of generators in the
statement define a perfect pairing by matching the basis characters
with the same index. Theorem~\ref{thm:fields} now gives the equivalence.
\end{proof}

In \eqref{eq:brauer}, the generators are paired by index, so
reordering one set of generators alone changes the pairing being tested.

\begin{remark}
The calculation above is a special case of Smith's embedding formula
\cite[Theorem~1.5]{Smith}, which in turn is a special case of a result
of Fr\"ohlich \cite{Frohlich}. To see the connection, consider
\(F(\sqrt{d_1},\ldots,\sqrt{d_r})/F\) with independent square
classes and let \(\sigma_j\) change the sign of \(\sqrt{d_j}\) alone.
In a nonsplit central extension of its Galois group by \(\Ftwo\), let \(z\)
generate the kernel and choose lifts \(\widetilde\sigma_j\).
Writing \(\widetilde\sigma_j^2=z^{\epsilon_j}\) and
\([\widetilde\sigma_i,\widetilde\sigma_j]=z^{\epsilon_{ij}}\), the
formula for the obstruction is
\[
\sum_j\epsilon_j(d_j,d_j)_F+\sum_{i<j}\epsilon_{ij}(d_i,d_j)_F.
\]
In \(G_b\), the coordinate lifts in either factor have square one
and commute with one another. Thus only commutators between
the two factors contribute. For the bases matched by \(b\), these
contributions are precisely the terms \((u_i,v_i)_F\). The same
description follows from Ledet's formula for extensions of direct
products \cite[Theorem~2.4]{Ledet2}.
\end{remark}

For \(p=2\), choose square-root generators \(\sqrt{u_i}\) for \(K\)
and \(\sqrt{v_j}\) for \(K'\) of the form in Corollary~\ref{cor:brauer}.
Write \(b=\sum_{i,j}c_{ij}\alpha_i\otimes\beta_j\) in the corresponding
Kummer bases. By the Albert--Brauer--Hasse--Noether theorem
\cite[Theorem~8.1.17]{NSW},
\(\mathcal C_{K,K'}(b)=0\) if and only if
\[
\prod_{i,j}(u_i,v_j)_w^{c_{ij}}=1
\]
at every place \(w\) of \(\Q\), where \((u_i,v_j)_w\) is the local
Hilbert symbol.

The next proposition gives a criterion for arbitrary \(p\) using
the images in \(\Gal(KK'/\Q)\) of tame inertia and Frobenius at
primes \(\ell\ne p\), together with the image of complex conjugation
when \(p=2\).

\begin{proposition}\label{prop:tame}
Let \(K,K'\) be elementary abelian \(p\)-extensions of \(\Q\) of the same degree, with \(K\cap K'=\Q\). For a prime \(\ell\), let \(D_\ell\) be the decomposition group in \(KK'/\Q\). At \(\ell\ne p\), let \(f_\ell\) be the image in \(D_\ell\) of an arithmetic Frobenius lift and \(t_\ell\) the image of a tame inertia generator. Write \(c_\infty\) for the image of complex conjugation in \(A_1\oplus A_2\).

For a bilinear pairing \(b:A_1\times A_2\to\Fp\), the cup-product obstruction \(\mathcal C_{K,K'}(b)\) in \eqref{eq:cup-map} vanishes if and only if the following conditions hold:
\begin{enumerate}
\item For odd \(p\), \(D_\ell\) is isotropic for \(\omega_b\) at each \(\ell\ne p\) ramified in \(KK'\).
\item For \(p=2\), \(q_b(c_\infty)=0\) and at each odd ramified prime \(\ell\) one has
\[
\omega_b(f_\ell,t_\ell)=\frac{\ell-1}{2}\,q_b(t_\ell)
\qquad\text{in }\Ftwo.
\]
\end{enumerate}
Each listed place imposes at most one linear equation on \(b\).
\end{proposition}

\begin{proof}
Let \(F=\Q(\zeta_p)\). Restriction from \(G_{\Q}\) to \(G_F\) on
\(H^2(-,\Fp)\) is injective, since its composite with corestriction
is multiplication by \([F:\Q]=p-1\). After a choice of
\(\Fp\simeq\mu_p\) over \(F\), the Kummer sequence identifies
\(H^2(G_F,\Fp)\) with \(\Br(F)[p]\). If a class is locally zero over
\(\Q\), its restriction is locally zero over \(F\), hence zero by
the local--global principle for the Brauer group. Injectivity of
restriction then gives vanishing over \(\Q\). By
Lemma~\ref{lem:lift-obstruction},
\(\mathcal C_{K,K'}(b)=0\) if and only if a local lift exists at every
place of \(\Q\).

Let \(\ell\ne p\). Any local lift to \(G_b\) factors through the tame
quotient, since wild inertia is pro-\(\ell\) and \(G_b\) is a \(p\)-group.
The standard presentation of the tame quotient
\cite[Theorem~7.5.3]{NSW} has profinite generators \(\varphi,\tau\),
a lift of arithmetic Frobenius and a tame inertia generator, with
the single defining relation \(\varphi\tau\varphi^{-1}=\tau^\ell\).
Thus a local lift exists precisely when \(f_\ell,t_\ell\) have lifts
\(\tilde f,\tilde t\) satisfying this relation. By the commutator formula
\eqref{eq:omega}, the relation becomes
\[
\tilde t^{\,\ell-1}=z^{\omega_b(f_\ell,t_\ell)},
\qquad z=(0,0,1).
\]
If \(t_\ell=0\), we can take \(\tilde t=1\).

For odd \(p\), the tame relation in \(A\) gives
\((\ell-1)t_\ell=0\). If \(t_\ell\ne0\), then
\(\ell\equiv1\pmod p\), and the left side of the displayed equation
is \(1\) because \(G_b\) has exponent \(p\) by
Lemma~\ref{lem:pairing-extension}. Thus the local condition
is \(\omega_b(f_\ell,t_\ell)=0\), which also holds when \(t_\ell=0\).
Since \(f_\ell,t_\ell\) generate \(D_\ell\), this is equivalent to
\(D_\ell\) being isotropic.

For \(p=2\), we have \(\tilde t^2=z^{q_b(t_\ell)}\), so the equation
becomes
\[
\omega_b(f_\ell,t_\ell)
 = \frac{\ell-1}{2}\,q_b(t_\ell)
 \qquad\text{in }\Ftwo.
\]
Every tame inertia generator has the same image \(t_\ell\) in this
case. Changing the Frobenius lift adds a multiple of \(t_\ell\) to
\(f_\ell\), leaving \(\omega_b(f_\ell,t_\ell)\) unchanged by alternation.

For odd \(p\), \(G_{\R}\) has order two, so \(H^2(G_{\R},\Fp)=0\).
Local Tate duality \cite[Theorem~7.2.6]{NSW} gives
\(H^2(G_{\Q_p},\Fp)=0\), since \(\Q_p\) contains no nontrivial
\(p\)-th roots of unity.

For \(p=2\), a lift at the real place exists exactly when a lift
of \(c_\infty\) squares to \(1\), or equivalently when
\(q_b(c_\infty)=0\). If the class vanishes there and at every odd
prime, the sum of its local Brauer invariants forces it to vanish
at \(2\).
\end{proof}

\subsection{Examples and constructions}

\begin{example}[Two quadratic fields]\label{ex:quartic}
Let \(u=\sqrt[4]{2}\) and \(L=\Q(u,i)\), with Galois group \(D_8\). Take \(K=\Q(\sqrt 2)\) and \(K'=\Q(\sqrt{-2})\), where \(\sqrt{-2}=iu^2\). Their fixing subgroups in \(D_8\) are Klein four groups. Set \(v=(1+i)/u\), so that \(v^2=\sqrt{-2}\). Take the quadratic characters \(\chi,\chi'\) for \(\Q(u)/K\) and \(\Q(v)/K'\), respectively. The central involution negates both \(u\) and \(v\), so \(\chi,\chi'\) have the same nontrivial central restriction and satisfy \eqref{eq:induction}. The class \((2,-2)_{\Q}\) is zero, since \(2\) is the norm of \(\sqrt{-2}\) from \(K'\).
\end{example}

\begin{example}[A construction from dihedral extensions]\label{ex:dihedral}
Let \(u_i,v_i\in\Q^\times\), for \(1\le i\le m\), have independent square classes, and suppose each \((u_i,v_i)_{\Q}\) vanishes. Put
\[
K=\Q(\sqrt{u_1},\ldots,\sqrt{u_m}),\qquad
K'=\Q(\sqrt{v_1},\ldots,\sqrt{v_m}),\qquad M=KK'.
\]
The norm criterion \cite[Main Theorem~5.4.4]{Voight} supplies \(\omega_i\in\Q(\sqrt{v_i})^\times\) of norm \(u_i\). The fields
\[
L_i=\Q(\sqrt{u_i},\sqrt{v_i},\sqrt{\omega_i})
\]
are dihedral extensions of degree eight; compare \cite[Theorem~2.2.7]{JLY}. Indeed, if \(\omega_i\) were a square in \(\Q(\sqrt{u_i},\sqrt{v_i})\), then \(\omega_i\) or \(\omega_i/u_i\) would be a square in \(\Q(\sqrt{v_i})\), whereas both have nonsquare norm. The coordinate involutions lift by fixing \(\sqrt{\omega_i}\) and by sending it to \(\sqrt{u_i}/\sqrt{\omega_i}\), respectively. Their lifts are involutions with commutator the central sign change.

The Galois group of the compositum of the \(L_i\) embeds in \(D_8^m\) and surjects onto its Frattini quotient by independence of the square classes. It is therefore all of \(D_8^m\). In Katayama's central product construction \cite[Proposition~3.3]{Katayama}, the central involution in the \(i\)-th factor negates \(\sqrt{\omega_i}\) and fixes all the other \(\sqrt{\omega_j}\). The kernel of the product of these signs fixes the field
\[
L=M\bigl(\sqrt{\omega_1\cdots\omega_m}\bigr).
\]
The images of the coordinate lifts show that this extension realizes \(G_b\) with \(b=\sum_i\alpha_i\otimes\beta_i\) in the Kummer bases. For the biquadratic fields \(F_1,F_5\) in \cite[Example~3.4]{Katayama}, the pairs can be chosen as \((5,-11)\) and \((-3,13)\): the elements \((3+\sqrt{-11})/2\) and \(7+2\sqrt{13}\) have norms \(5\) and \(-3\), respectively.
\end{example}

\Needspace{7\baselineskip}
\begin{example}[Cancellation of quaternion classes]\label{ex:cancellation}
Take
\[
K=\Q(\sqrt{-5},\sqrt{-3}),\qquad K'=\Q(\zeta_8),
\]
where \(\zeta_8\) is a primitive eighth root of unity. These two biquadratic fields are linearly disjoint. The table lists the ramified places of all \((a,b)_{\Q}\) with \(a,b\) representing nontrivial classes defining quadratic subfields of \(K,K'\), respectively. See \cite[Chapters~12 and~14]{Voight} for the local formulas.
\[
\begin{array}{c|ccc}
 a\backslash b & -1 & -2 & 2\\ \hline
 -5 & \{2,\infty\} & \{5,\infty\} & \{2,5\}\\
 -3 & \{3,\infty\} & \{2,\infty\} & \{2,3\}\\
 15 & \{2,3\} & \{2,5\} & \{3,5\}
\end{array}
\]
Every entry is nonempty, so no choice of generators puts this pair in the setting of Example~\ref{ex:dihedral}. But \((-5,-1)_{\Q}\) and \((-3,-2)_{\Q}\) have the same ramified places and hence the same Brauer class. Their sum is zero, so Corollary~\ref{cor:brauer} applies.

A solution is \(L=M(\sqrt{\omega})\), where \(M=KK'\) and \(\omega=5-u+v+uv\) for \(u=\sqrt{-5}\), \(v=\sqrt{-3}\). In Smith's construction \cite[Theorem~3.1]{Smith}, the three norm elements may be taken to be \(v,1+u,3+uv\), whose product is \(3\omega\). Here is a direct verification with the prescribed quotient. Write \(i=\sqrt{-1}\), \(w=\sqrt{-2}\), and let \(\sigma_u,\sigma_v,\sigma_i,\sigma_w\) change the sign of the indicated radical and fix the other three. We have
\[
\begin{aligned}
\omega\sigma_u(\omega)&=12=(2iv)^2,\\
\omega\sigma_v(\omega)&=-2(1+u)^2=\bigl(w(1+u)\bigr)^2,\\
(1-u)\sigma_v(\omega)&=-(1+u)\sigma_u(\omega).
\end{aligned}
\]
If \(s^2=\omega\) with \(s\in M\), then \(\sigma_i(s)=\pm s\) and \(\sigma_u(s)=\pm(2iv/\omega)s\). These two automorphisms could not commute on \(s\), since \(\sigma_i\) negates the multiplier \(2iv/\omega\). Thus \(\omega\) is not a square in \(M\).

The first two identities give lifts of \(\sigma_u,\sigma_v\) to \(L\) by multiplying \(\sqrt{\omega}\) by \(2iv/\omega\) and \(w(1+u)/\omega\), respectively. Both lifts square to the identity. Lift \(\sigma_i,\sigma_w\) by fixing \(\sqrt{\omega}\). The third identity shows that the lifts of \(\sigma_u,\sigma_v\) commute. The signs of the multipliers give the two nontrivial commutators, for the pairs \((\sigma_u,\sigma_i)\) and \((\sigma_v,\sigma_w)\). Thus \(L/\Q\) realizes \(G_b\) with the two prescribed pairs of basis elements.
\end{example}

\begin{example}[Two cyclic cubic fields]\label{ex:cubic}
Let \(K,K'\) be the cubic subfields of \(\Q(\zeta_7)\) and
\(\Q(\zeta_{181})\), respectively. Since \(181\equiv-1\pmod7\)
and \(7^{60}\equiv1\pmod{181}\), each conductor prime is a cube
modulo the other and splits in the cubic field of the other
conductor. The decomposition groups at \(7\) and \(181\), the only
ramified primes in \(KK'/\Q\), are cyclic and hence isotropic for
\(\omega_b\). By Proposition~\ref{prop:tame}, the obstruction
vanishes for both perfect pairings \(b\). Theorem~\ref{thm:fields}
then gives two classes of pairs up to simultaneous twist. Katayama
and Kida \cite[Example~3.4]{KatayamaKida} construct a Heisenberg
extension of degree \(27\) realizing this pair of fields.

The exclusion of \(\ell=p\) from the test is illustrated by the
cubic subfields \(K,K'\) of \(\Q(\zeta_9)\) and \(\Q(\zeta_{19})\),
respectively. The only ramified prime other than \(3\) is \(19\).
Since \(19\equiv1\pmod9\), it splits in \(K\), so \(D_{19}\) is cyclic
and hence isotropic. The obstruction vanishes by
Proposition~\ref{prop:tame}, and Theorem~\ref{thm:fields} gives
characters with isomorphic inductions. At \(3\), the decomposition
group in \(KK'/\Q\) is the whole Galois group, since \(3\) is
totally ramified in \(K\) and inert in \(K'\)
(as \(3^6\equiv7\pmod{19}\)). This group is not isotropic for any
perfect pairing, even though the embedding problem has a solution.
\end{example}

\subsection{Counting the inducing fields}\label{subsec:counting}

To count the inducing fields of a fixed representation, let \(L/\Q\)
be a finite Galois extension with extraspecial group \(G\) of order \(p^{2m+1}\),
of plus type for \(p=2\) and of exponent \(p\) for odd \(p\).
Write \(Z=Z(G)\) and \(V=G/Z\). Fix an elementary abelian maximal
abelian subgroup \(H\), put \(K=L^H\), and let \(\chi:G_K\to\mu_p\)
factor through \(H\) with nontrivial restriction \(\lambda\) to \(Z\).
Set \(\rho=\Ind_{G_K}^{G_\Q}\chi\). The representation \(\rho\)
restricts the inducing fields to certain subfields of \(L\), which
we can describe in terms of \(V\).

\begin{lemma}\label{lem:inducing-fields}
If \(\chi':G_{K'}\to\mu_p\) satisfies \eqref{eq:induction} for a
number field \(K'\), then \(K'\subseteq L^Z\) and \(\chi'\) descends
to a character of \(H'=\Gal(L/K')\) extending \(\lambda\).
The subspace \(W=H'/Z\) is a Lagrangian for \(B\) on \(V\).
For \(p=2\) it is also totally singular for \(q_G\).
\end{lemma}

\begin{proof}
Theorem~\ref{thm:groups} gives \(\ker\rho=G_L\). In the coset basis
of \(\Ind_{G_{K'}}^{G_\Q}\chi'\), this kernel fixes the identity
coset and acts trivially on its line. Thus \(G_L\subseteq\ker\chi'\),
so \(K'\subseteq L\) and \(\chi'\) descends to \(H'\).

Let \(z\) generate \(Z\). If \(z\) were outside \(H'\), its
centrality would imply that it fixes no coset of \(H'\), giving
trace zero in the induction. But \(\operatorname{tr}\rho(z)
=p^m\lambda(z)\ne0\), so \(z\in H'\). The trace on the center is
then \(p^m\chi'|_Z\), so \(\chi'|_Z=\lambda\). In particular
\(K'\subseteq L^Z\).

The commutators and \(p\)-th powers in \(H'\) lie in \(Z\), and
\(\chi'\) kills them because it is a character with values in
\(\mu_p\). Its restriction to \(Z\) is faithful. Hence \(H'\) is
elementary abelian. Since \([G:H']=\dim\rho=p^m\), the isotropic
subspace \(H'/Z\) has dimension \(m\) and is Lagrangian.
For \(p=2\) it is totally singular by Lemma~\ref{lem:singular-lagrangians}.
\end{proof}

The next lemma gives the converse and describes all the inducing
characters over the resulting field.

\begin{lemma}\label{lem:characters-over-field}
Let \(W\subseteq V\) be a Lagrangian, assumed totally singular when
\(p=2\), and let \(H'\) be its inverse image in \(G\). Then
\(K'=L^{H'}\) is Galois over \(\Q\). The characters of \(G_{K'}\)
satisfying \eqref{eq:induction} are exactly the pullbacks of the
extensions of \(\lambda\) to \(H'\). There are \(p^m\) such
characters, and \(\Gal(K'/\Q)\) acts simply transitively on them
by conjugation.
\end{lemma}

\begin{proof}
The inverse image \(H'\) is normal because it contains \(Z\). It is
elementary abelian for odd \(p\) by the exponent of \(G\), and for
\(p=2\) by Lemma~\ref{lem:singular-lagrangians}. Thus \(\lambda\)
extends to \(H'\) with values in \(\mu_p\); all extensions induce
\(\rho\) by Theorem~\ref{thm:groups}, and the preceding lemma shows
that they exhaust the possibilities. The ratio of two extensions
is a character of \(H'/Z\), giving \(p^m\) choices. If
\(\psi\) is one extension, then
\(\psi(ghg^{-1})/\psi(h)=\lambda([g,h])\) for \(h\in H'\).
The map \(gH'\mapsto\lambda([g,-])\) is an isomorphism from
\(G/H'\) to \(\Hom(H'/Z,\mu_p)\), since \(W^\perp=W\) and both
groups have order \(p^m\). This gives the claimed action.
\end{proof}

The two lemmas give a bijection between the inducing fields and the
indicated Lagrangians. The condition \(K\cap K'=\Q\) further asks
that \(H'/Z\) be complementary to \(H/Z\), by Galois correspondence.

\begin{proposition}\label{prop:count}
In the above setting, the numbers of fields \(K'\) admitting a
character \(\chi':G_{K'}\to\mu_p\) satisfying \eqref{eq:induction}
are as follows.
\[
\begin{array}{c|c|c}
 & \text{All }K' & \text{With }K\cap K'=\Q \\ \hline
p=2 & 2\displaystyle\prod_{i=1}^{m-1}(2^i+1) & 2^{\binom m2} \\[2pt]
p\text{ odd} & \displaystyle\prod_{i=1}^{m}(p^i+1) & p^{\binom{m+1}{2}} .
\end{array}
\]
The first column of counts includes \(K'=K\). Every field counted is
Galois over \(\Q\) and lies in \(L^Z\). Over each such field there
are \(p^m\) choices of \(\chi'\), permuted simply transitively by
\(\Gal(K'/\Q)\).
\end{proposition}

\begin{proof}
\emph{All inducing fields.}
Let \(a_m\) be the number of Lagrangians in a symplectic space \(V\)
of dimension \(2m\) over \(\Fp\) for odd \(p\). For \(p=2\), take
\(V\) to be a hyperbolic quadratic space of dimension \(2m\) and let
\(a_m\) count its totally singular Lagrangians. Set \(a_0=1\).
For \(m\geq1\), we count pairs \((\ell,W)\), where \(W\) is one of
the Lagrangians counted by \(a_m\) and \(\ell\) is a line in \(W\).

First fix \(W\). Since \(\dim W=m\), there are
\((p^m-1)/(p-1)\) choices for \(\ell\). Counting by \(W\) therefore
gives \(a_m(p^m-1)/(p-1)\) pairs.

Now fix a line \(\ell\) in \(V\), assumed singular when \(p=2\).
Every \(W\) containing \(\ell\) lies in \(\ell^\perp\), since \(W\)
is isotropic. The quotient \(\ell^\perp/\ell\) is symplectic of
dimension \(2m-2\). For \(p=2\), the quadratic form is constant on
the cosets of \(\ell\) in \(\ell^\perp\), so it descends to the
quotient. Choose a hyperbolic plane \(S\) containing \(\ell\).
Then \(\ell^\perp=\ell\oplus S^\perp\), so the quotient is isometric
to \(S^\perp\), which is hyperbolic by additivity of the Arf invariant.
The map \(W\mapsto W/\ell\) thus gives a bijection with the
Lagrangians in \(\ell^\perp/\ell\), totally singular when \(p=2\).
The inverse takes a Lagrangian in the quotient to its inverse
image in \(\ell^\perp\). Hence there are \(a_{m-1}\) choices of
\(W\) for each \(\ell\). Writing \(N_m\) for the number of lines
in \(V\) for odd \(p\) and the number of singular lines for \(p=2\),
the count by \(\ell\) gives \(N_m a_{m-1}\) pairs.

Equating the two
counts gives
\[
a_m\,\frac{p^m-1}{p-1}=N_m a_{m-1}.
\]

For odd \(p\) every line is isotropic, so \(N_m=(p^{2m}-1)/(p-1)\).
For \(p=2\) the Gauss sum in Lemma~\ref{lem:arf} shows that the
hyperbolic form has \(2^{2m-1}+2^{m-1}\) zeros including zero.
Each nonzero zero spans a different singular line, giving
\(N_m=(2^m-1)(2^{m-1}+1)\). Substitution gives
\[
a_m=
\begin{cases}
(2^{m-1}+1)a_{m-1}, & p=2,\\
(p^m+1)a_{m-1}, & p\text{ odd}.
\end{cases}
\]
Iterating from \(a_0=1\) proves the first count.

\emph{Inducing fields disjoint from \(K\).}
Put \(U=H/Z\). Since \(H,H'\) are normal in \(G\), Galois
correspondence identifies \(K\cap K'=\Q\) with \(HH'=G\).
Both \(U\) and \(W=H'/Z\) have dimension \(m\), so this is exactly
the condition \(V=U\oplus W\). Choose a Lagrangian complement \(W_0\)
to \(U\), totally singular if \(p=2\) by Proposition~\ref{prop:arf}.
Every linear complement of \(U\) is the graph
\[
W_T=\{w+Tw:w\in W_0\}
\]
of a unique linear map \(T:W_0\to U\).
The pairing \(B|_{U\times W_0}\) is perfect, so these maps correspond
to bilinear forms on \(W_0\) via \(s(w,w')=B(Tw,w')\). Because
\(U\) and \(W_0\) are isotropic,
\[
B(w+Tw,w'+Tw')=s(w,w')-s(w',w).
\]
For odd \(p\), \(W_T\) is therefore Lagrangian precisely when \(s\)
is symmetric. For \(p=2\), both \(U\) and \(W_0\) are totally
singular, so \(q_G(w+Tw)=s(w,w)\). Here the condition is that \(s\)
be alternating. The symmetric forms have dimension
\(\binom{m+1}{2}\), and the alternating forms have dimension
\(\binom m2\), giving the second count. Under \(W_0\simeq V/U\simeq
U^\vee\), changing the choice of \(W_0\) translates the parameter
space, so the disjoint fields form a torsor under
\(\operatorname{Sym}^2 U\) for odd \(p\) and \(\bigwedge^2 U\)
for \(p=2\). The assertions about \(\chi'\) follow from
Lemma~\ref{lem:characters-over-field}.
\end{proof}

Katayama \cite[Lemma~3.2 and Theorem~3.1]{Katayama} counts the
maximal abelian inducing subgroups when the order of the characters
is unrestricted. For odd \(p\) in Proposition~\ref{prop:count},
all of these subgroups are elementary abelian, so the two total
counts agree. For \(p=2\), characters of order two select
the totally singular Lagrangians among the symplectic Lagrangians.

\section{Quadratic twists of an elliptic curve}\label{sec:elliptic}

Fix an elliptic curve \(E_0/\Q\), and write
\(E_{0,F}^{(\chi)}\) for the twist of its base change to \(F\) by
\(\chi\), allowing the trivial character. We compare the finite
Hasse--Weil \(L\)-functions in their half-plane of absolute
convergence.

\begin{proposition}\label{prop:twist-L}
Let \(K,K'\) be number fields and \(\chi:G_K\to\{\pm1\}\), \(\chi':G_{K'}\to\{\pm1\}\) continuous characters. If \eqref{eq:induction} holds, then
\begin{equation}\label{eq:twist-L}
L(s,E_{0,K}^{(\chi)})=L(s,E_{0,K'}^{(\chi')}).
\end{equation}
If \(E_0\) has no complex multiplication, then \eqref{eq:twist-L} also implies \eqref{eq:induction}.
\end{proposition}

\begin{proof}
Fix a prime \(\ell\). Let \(V=V_\ell(E_0)\) be the rational \(\ell\)-adic Tate module of \(E_0\),
and write \(\rho_{E_0,\ell}\) for the action of \(G_{\Q}\) on \(V\).
Put \(\rho=\Ind_{G_K}^{G_{\Q}}\chi\) and
\(\rho'=\Ind_{G_{K'}}^{G_{\Q}}\chi'\), both realized over \(\Q_\ell\). Twisting the Tate module and applying the projection formula gives
\[
\Ind_{G_K}^{G_{\Q}}V_\ell(E_{0,K}^{(\chi)})
 \simeq V\otimes_{\Q_\ell}\rho,
\]
and likewise for \(K',\chi'\).

If \(\rho,\rho'\) are isomorphic over \(\C\), their characters agree, so the two finite-image inductions are also isomorphic over \(\Q_\ell\). Applying Artin formalism to the isomorphism above gives equality of the Euler factors of the two twists at each rational prime, by choosing \(\ell\) different from that prime.

For the converse, assume \(E_0\) has no complex multiplication. We use the trace argument of \cite[Section~2]{Chida}. Equality of the \(L\)-functions identifies their Dirichlet coefficients at powers of each rational prime, and hence the Euler factors of the two induced Tate modules at that prime. At primes where \(V\otimes\rho\) and \(V\otimes\rho'\) are unramified, their Frobenius traces therefore agree. By the Chebotarev density theorem and continuity, we have
\[
\operatorname{tr}\rho_{E_0,\ell}(g)\,\operatorname{tr}\rho(g)
=\operatorname{tr}\rho_{E_0,\ell}(g)\,\operatorname{tr}\rho'(g)
\qquad (g\in G_{\Q}).
\]
Let \(N=\ker\rho\cap\ker\rho'\). The functions \(\operatorname{tr}\rho\) and \(\operatorname{tr}\rho'\) are constant on each coset \(gN\). By Serre's open image theorem \cite[Section~4.4, Theorem~3]{SerreOpen}, \(\rho_{E_0,\ell}(G_{\Q})\) is open in \(\GL_2(\Q_\ell)\). The subgroup \(\rho_{E_0,\ell}(N)\) is closed and of finite index in that image, so \(\rho_{E_0,\ell}(gN)\) is open too. The matrix trace does not vanish on any nonempty open subset of \(\GL_2(\Q_\ell)\). Choose \(u\in gN\) with \(\operatorname{tr}\rho_{E_0,\ell}(u)\ne0\). Cancelling its trace gives
\[
\operatorname{tr}\rho(g)=\operatorname{tr}\rho(u)
 =\operatorname{tr}\rho'(u)=\operatorname{tr}\rho'(g).
\]
Thus the two inductions have the same character.
\end{proof}

\begin{corollary}\label{cor:elliptic}
Let \(K,K'\) be nontrivial finite Galois extensions of \(\Q\) with \(K\cap K'=\Q\), and let \(E_0/\Q\) be a non-CM elliptic curve. There are quadratic twists of its base changes to \(K\) and \(K'\) with the same \(L\)-function if and only if the fields admit generators satisfying \eqref{eq:brauer}.
\end{corollary}

\begin{proof}
Proposition~\ref{prop:twist-L} reduces the assertion to \eqref{eq:induction}. The proof of Theorem~\ref{thm:groups}, applied to the common faithful quotient, shows that neither character can be trivial. Corollary~\ref{cor:brauer} then gives the criterion.
\end{proof}

We can also fix one twist and count its partners. In the following
result the curve over the second field may be any elliptic curve
with the same \(L\)-function.

\Needspace{5\baselineskip}
\begin{corollary}\label{cor:count-elliptic}
Let \(E_0/\Q\) be a non-CM elliptic curve. Take \(p=2\) and \(L,K,\chi\) as in Proposition~\ref{prop:count}, and suppose an elliptic curve \(E/K\) satisfies \(E\sim_K E_{0,K}^{(\chi)}\). The number of fields \(K'\) admitting an elliptic curve \(E'/K'\) with \(L(s,E')=L(s,E)\) is
\[
2\prod_{i=1}^{m-1}(2^i+1),
\]
including \(K'=K\). Of these fields, \(2^{\binom m2}\) satisfy \(K\cap K'=\Q\). Each field gives exactly \(2^m\) isogeny classes over \(K'\) with this \(L\)-function, and \(\Gal(K'/\Q)\) acts simply transitively on these classes.
\end{corollary}

\begin{proof}
Let \(E'/K'\) have the same \(L\)-function as \(E\), and put \(A=\operatorname{Res}_{K/\Q} E\) and \(A'=\operatorname{Res}_{K'/\Q} E'\). Artin formalism gives \(L(s,A)=L(s,A')\). By Faltings's isogeny theorem, \(A\sim_{\Q}A'\). Using the product decomposition of a Weil restriction over \(\overline{\Q}\) gives
\[
\prod_{\sigma:K'\hookrightarrow\overline{\Q}}(E')^\sigma
 \ \cong\ A'_{\overline{\Q}}
 \ \sim_{\overline{\Q}}\ A_{\overline{\Q}}
 \ \sim_{\overline{\Q}}\ E_{0,\overline{\Q}}^{[K:\Q]}.
\]
The last isogeny follows from \(E\sim_K E_{0,K}^{(\chi)}\): each conjugate \(E^\tau\), for \(\tau:K\hookrightarrow\overline{\Q}\), is geometrically isogenous to \(E_0\). Restrict an isogeny from the product on the left to the factor \(E'_{\overline{\Q}}\) and project to a factor \(E_{0,\overline{\Q}}\) with nonzero image. It follows that \(E'_{\overline{\Q}}\sim_{\overline{\Q}}E_{0,\overline{\Q}}\).

To descend an isogeny after a twist, choose an isogeny
\(f:E_{0,\overline{\Q}}\to E'_{\overline{\Q}}\) and consider the
\(G_{K'}\)-action on
\[
\mathcal H=\Hom_{\overline{\Q}}(E_{0,\overline{\Q}},E'_{\overline{\Q}})
   \otimes_{\mathbb Z}\Q.
\]
Composition with \(f\) identifies \(\operatorname{End}^0(E_{0,\overline{\Q}})=\Q\)
with \(\mathcal H\), so \(f\) spans \(\mathcal H\). The action on \(\mathcal H\) has finite image because \(f\) is defined over a finite extension of \(K'\). Thus \(g(f)=\chi'(g) f\) with \(\chi':G_{K'}\to\{\pm1\}\). For the twist \(E_{0,K'}^{(\chi')}\), choose the geometric isomorphism \(\iota:E_{0,K'}^{(\chi')}\to E_{0,K'}\) with \(g(\iota)=\chi'(g)\iota\). Then
\[
g(f\circ\iota)=\chi'(g)^2 (f\circ\iota)=f\circ\iota
\qquad (g\in G_{K'}),
\]
so \(E'\sim_{K'} E_{0,K'}^{(\chi')}\). The action on \(\mathcal H\) recovers
\(\chi'\) from the \(K'\)-isogeny class because composition with a
\(K'\)-isogeny induces an isomorphism of the corresponding
\(G_{K'}\)-modules. In particular, distinct \(\chi'\) give distinct classes.

Proposition~\ref{prop:twist-L} now identifies the characters giving \(L(s,E')=L(s,E)\) with those satisfying \eqref{eq:induction}. Proposition~\ref{prop:count} counts the fields and characters, and the bijection with isogeny classes respects conjugation.
\end{proof}

When \(\Gal(L/\Q)\simeq D_8\), there is exactly one field \(K'\ne K\)
over which a curve can have the same \(L\)-function as \(E/K\).
Both \(K\) and \(K'\) are quadratic, and over each of them there are
two distinct isogeny classes with that \(L\)-function. The nonidentity
automorphism of the field interchanges its two classes. In
Example~\ref{ex:quartic}, the twist by \(\sqrt2\) over \(\Q(\sqrt2)\)
has as its partners over \(\Q(\sqrt{-2})\) the twists by
\(\sqrt{-2}\) and \(-\sqrt{-2}\).

Let \(K,K'\) be nontrivial finite Galois extensions of \(\Q\) with \(K\cap K'=\Q\), and let \(E/K,E'/K'\) be non-CM. If \(L(s,E)=L(s,E')\), the theorem of Chida, Ito, and Yoshikawa quoted in the introduction gives
\[
E\sim_K E_{0,K}^{(\chi)},\qquad E'\sim_{K'} E_{0,K'}^{(\chi')},
\qquad
\rho=\Ind_{G_K}^{G_\Q}\chi\simeq\Ind_{G_{K'}}^{G_\Q}\chi'
\]
for a common \(E_0/\Q\) and quadratic characters \(\chi,\chi'\).
The curve \(E_0\) is non-CM because it is geometrically isogenous to
\(E\). Consequently these field pairs admit arithmetically equivalent
non-CM curves precisely when they satisfy \eqref{eq:brauer}. If a fixed
non-CM \(E/K\) has such a partner over one linearly disjoint Galois field,
put \(L=\overline{\Q}^{\,\ker\rho}\) and \(G=\Gal(L/\Q)\).
Corollary~\ref{cor:arithmetic-groups} and Theorem~\ref{thm:groups} give
\[
[K:\Q]=2^m,\qquad
|G|=2^{2m+1},\qquad \chi|_{Z(G)}\ne1.
\]
Here the last restriction denotes the descended character. Thus \(E\) satisfies the hypotheses of Corollary~\ref{cor:count-elliptic}, which also counts the partners over fields not linearly disjoint from \(K\).


\begin{thebibliography}{10}

\bibitem{Arf}
C.~Arf, \emph{Untersuchungen \"uber quadratische Formen in K\"orpern der
  Charakteristik 2. (Teil I.)}, J. Reine Angew. Math. \textbf{183} (1941),
  148--167 (German).

\bibitem{Chida}
M.~Chida, \emph{On arithmetic equivalence of elliptic curves over number
  fields},
  \href{https://www.kurims.kyoto-u.ac.jp/~kyodo/kokyuroku/contents/pdf/2332-13.pdf}{S\=urikaiseki\-kenky\=usho
  K\=oky\=uroku} (2026), no.~2332, 144--151 (Japanese).

\bibitem{CTSkorobogatov}
J.-L. Colliot-Th{\'e}l{\`e}ne and A.~N. Skorobogatov, \emph{The
  {Brauer--Grothendieck} group}, Ergeb. Math. Grenzgeb. (3), vol.~71, Springer,
  Cham, 2021.

\bibitem{Frohlich}
A.~Fr{\"o}hlich, \emph{Orthogonal representations of {Galois} groups,
  {Stiefel--Whitney} classes and {Hasse--Witt} invariants}, J. Reine Angew.
  Math. \textbf{360} (1985), 84--123.

\bibitem{Gassmann}
F.~Gassmann, \emph{{Bemerkungen zur vorstehenden Arbeit von Hurwitz}}, Math. Z.
  \textbf{25} (1926), 665--675 (German).

\bibitem{Huppert}
B.~Huppert, \emph{{Endliche Gruppen I}}, Grundlehren Math. Wiss., vol. 134,
  Springer-Verlag, Berlin-New York, 1967 (German).

\bibitem{Ishii}
H.~Ishii, \emph{On the coincidence of {$L$}-functions}, Japan. J. Math. (N.S.)
  \textbf{12} (1986), no.~1, 37--44.

\bibitem{JLY}
C.~U. Jensen, A.~Ledet, and N.~Yui, \emph{Generic polynomials: constructive
  aspects of the inverse {Galois} problem}, Math. Sci. Res. Inst. Publ.,
  vol.~45, Cambridge University Press, Cambridge, 2002.

\bibitem{Katayama}
Y.~Katayama, \emph{{Hecke} {$L$}-functions of certain subextensions in an
  extraspecial extension}, SUT J. Math. \textbf{59} (2023), no.~1, 1--10.

\bibitem{KatayamaKida}
Y.~Katayama and M.~Kida, \emph{Coincidence of {$L$}-functions}, Acta Arith.
  \textbf{204} (2022), no.~4, 369--385.

\bibitem{KMW}
M.~Kida, K.~Matsukawa, and H.~Watanabe, \emph{On multiply induced characters},
  J. Pure Appl. Algebra \textbf{230} (2026), no.~12, Paper No.~108430,
  \href{https://arxiv.org/abs/2609.04764}{arXiv:2609.04764}.

\bibitem{Ledet2}
A.~Ledet, \emph{On {$2$}-groups as {Galois} groups}, Canad. J. Math.
  \textbf{47} (1995), no.~6, 1253--1273.

\bibitem{LiRudnick}
W.-C.~W. Li and Z.~Rudnick, \emph{Pair arithmetical equivalence for quadratic
  fields}, Math. Z. \textbf{299} (2021), no.~1-2, 797--826.

\bibitem{NSW}
J.~Neukirch, A.~Schmidt, and K.~Wingberg, \emph{Cohomology of number fields},
  second ed., Grundlehren Math. Wiss., vol. 323, Springer-Verlag, Berlin, 2008.

\bibitem{Perlis}
R.~Perlis, \emph{On the equation {$\zeta_K(s)=\zeta_{K'}(s)$}}, J. Number
  Theory \textbf{9} (1977), no.~3, 342--360.

\bibitem{SerreOpen}
J.-P. Serre, \emph{Propri\'et\'es galoisiennes des points d'ordre fini des
  courbes elliptiques}, Invent. Math. \textbf{15} (1972), no.~4, 259--331
  (French).

\bibitem{SerreFinite}
\bysame, \emph{Linear representations of finite groups}, Grad. Texts in Math.,
  vol.~42, Springer-Verlag, New York-Heidelberg, 1977, Translated from the
  second {French} edition by Leonard L. Scott.

\bibitem{Smith}
T.~L. Smith, \emph{Extra-special groups of order {$32$} as {Galois} groups},
  Canad. J. Math. \textbf{46} (1994), no.~4, 886--896.

\bibitem{Taylor}
D.~E. Taylor, \emph{The geometry of the classical groups}, Sigma Ser. Pure
  Math., vol.~9, Heldermann Verlag, Berlin, 1992.

\bibitem{Voight}
J.~Voight, \emph{Quaternion algebras}, Grad. Texts in Math., vol. 288,
  Springer, Cham, 2021.

\end{thebibliography}
\end{document}